\documentclass[12pt,oneside,a4paper,reqno]{amsart}

\usepackage{amssymb}
\usepackage{amsmath}
\usepackage{amsthm}
\usepackage{amscd}
\usepackage[all]{xy}
\usepackage{longtable}
\usepackage{mathrsfs}

\usepackage{bm}

\usepackage{comment}

\usepackage{graphicx,xcolor}
\usepackage{pict2e}

\usepackage{tikz}
\usetikzlibrary{cd}

\usepackage{todonotes}

\usepackage{hyperref}
\hypersetup{
    colorlinks=true,
    linkcolor=red,
    citecolor=blue
}

\usepackage{tikz}
\usetikzlibrary{cd}

\usepackage{geometry}
\theoremstyle{plain}

\newtheorem*{corollary}{Corollary}
\newtheorem*{theoremnonum}{Theorem}

\makeatletter
\newcommand{\mainthmlabel}[1]{%
  \phantomsection
  \def\@currentlabel{Main Theorem}%
  \label{#1}%
}
\makeatother

\theoremstyle{definition}

\newtheorem{remark-theorem}[theorem]{Remark-Theorem}

\newtheorem{step}{Step}

\newcounter{setting}

\newcommand{\kah}{K\"{a}hler }

\newcommand{\dbar}{\overline{\partial}}

\newcommand{\cal}[1]{\mathcal{#1}}

\newcommand{\tl}[1]{\widetilde{#1}}


\begin{document}
\title
[Failure of Kodaira--Akizuki--Nakano type finiteness] 
{Failure of Kodaira--Akizuki--Nakano type finiteness \\ for singular positive line bundles}
\author{Yuta Watanabe}
\address{Department of Mathematics, Faculty of Fundamental Science and Engineering, Chuo University.
1-13-27 Kasuga, Bunkyo-ku, Tokyo 112-8551, Japan}
\email{{\tt wyuta.math@gmail.com}, {\tt wyuta@math.chuo-u.ac.jp}}

\begin{abstract}
  In this paper, Ramanujam's counterexample is generalized to weakly pseudoconvex complex manifolds by blowing up closed discrete subsets.
  Consequently, under singular positivity, the dimensions of Dolbeault cohomology groups of bidegree $(p,p)$ in the Kodaira--Akizuki--Nakano range can be any prescribed positive integer or infinite, even when the multiplier ideal sheaf is trivial.
\end{abstract}


\maketitle





\section{Introduction}

Let $X$ be a compact complex manifold of dimension $n$, and let $L$ be a positive holomorphic line bundle on $X$.
The classical Kodaira--Akizuki--Nakano vanishing theorem \cite{Kod53,AN54} asserts that
\[
  H^q(X,\Omega_X^p\otimes L)=0 \quad\text{for any }\, p+q>n,
\]
which also holds on weakly pseudoconvex complex manifolds (cf.\ \cite{Dem-book}).
Furthermore, on a weakly pseudoconvex complex manifold $X$, Ohsawa \cite[Theorem 1]{Ohs81}, building on \cite{Ohs79b}, established the finiteness theorem
\[
  \dim_{\mathbb{C}}H^q(X,\Omega_X^p\otimes L)<+\infty
  \quad\text{for any }\, p+q>n,
\]
when $L$ admits a smooth Hermitian metric whose curvature is positive outside a compact subset of $X$, 
by using estimates for the finiteness of $L^2$-cohomology groups, with recent developments in \cite{Ohs26,CL26}.

On the other hand, consider the case where $L$ admits a singular Hermitian metric $h$ with a strictly positive curvature current, 
that is, $i\Theta_{L,h}\geq\omega$ in the sense of currents for some Hermitian metric $\omega$ on $X$.
Such a singular Hermitian metric $h$ is said to be \textit{singular positive}.
When $X$ is compact, the existence of such a metric is equivalent to the bigness of $L$ (cf. \cite{Dem93}).
Note that these two notions do not necessarily coincide on non-compact weakly pseudoconvex manifolds (see \cite{Ohs79a,Wat24}).
In this setting, it is natural to consider the cohomology groups twisted by the multiplier ideal sheaf
\[
  H^q(X,\Omega_X^p\otimes L\otimes\mathscr{I}(h)).
\]
In the top holomorphic degree, i.e., $p=n$, the Nadel--Demailly vanishing theorem holds \cite{Nad90,Dem93}, 
while in the top antiholomorphic degree, i.e., $q=n$, Bogomolov--Sommese type vanishing theorems have recently been established \cite{Wat23,LMNWZ25,MQZ26}.
In particular, these latter results have also been extended to logarithmic sheaves \cite{Wat26a,Wat26b}.
For general bidegrees, however, Ramanujam-type counterexamples shows that Kodaira--Akizuki--Nakano type vanishing fails even for nef and big line bundles on projective manifolds 
(cf. \cite{Ram72,RYY20,Wat23,Wat26a}).

In this paper, we generalize Ramanujam's counterexample to weakly pseudoconvex complex manifolds, thereby showing that, 
for holomorphic line bundles equipped with singular positive Hermitian metrics, not only Kodaira--Akizuki--Nakano type vanishing but also the finite-dimensionality of the cohomology groups fails in general. 
More precisely, we establish the following result.

\begin{theoremnonum}
  Let $X$ be a connected weakly pseudoconvex complex manifold of dimension $n$ with $n\geq 3$, and let $L$ be a positive holomorphic line bundle on $X$.
  For any $N\in\mathbb{N}\cup\{+\infty\}$, set $\cal{N}:=\{1,\ldots,N\}$ and take a closed discrete subset $Z=\{x_j\}_{j\in\cal{N}}$ of $X$ consisting of $N$ distinct points, and let $\pi:\tl{X}\longrightarrow X$ be the blow-up of $X$ along $Z$.
  Then $\tl{X}$ is a weakly pseudoconvex K\"ahler manifold, and there exists a singular Hermitian metric $\tl{h}$ on the pullback line bundle $\tl{L}:=\pi^*L$ satisfying the following properties:
  \begin{itemize}
    \item $i\Theta_{\tl{L},\tl{h}}\geq\tl{\omega}$ in the sense of currents for some \kah metric $\tl{\omega}$ on $\tl{X}$, i.e., $\tl{h}$ is singular positive on $\tl{X}$,
    \item $\tl{h}$ has analytic singularities modulo smooth functions along the exceptional divisor $E:=\pi^{-1}(Z)$ and is smooth on $\tl{X}\setminus E$,
    \item $\mathscr{I}(\tl{h})=\mathcal{O}_{\tl{X}}$ on $\tl{X}$,
    \item for every integer $p$ with $n/2<p\leq n-1$, we have
    \[
      \dim_{\mathbb{C}}H^p\bigl(\tl{X},\Omega_{\tl{X}}^p\otimes\tl{L}\otimes\mathscr{I}(\tl{h})\bigr)=N.
    \]
  \end{itemize}
\end{theoremnonum}

If $N=+\infty$, the closed discreteness of $Z$ implies that $X$ is non-compact.
In particular, this case shows that, in Ohsawa's finiteness theorem \cite[Theorem 1]{Ohs81}, the compactness assumption on the set where the curvature of a smooth Hermitian metric fails to be positive is essential and cannot be removed in general.
Indeed, if $h$ is a smooth Hermitian metric on $L$ with positive curvature, then $\pi^*h$ is a smooth Hermitian metric on $\tl{L}$ whose curvature is positive on $\tl{X}\setminus E$, although the corresponding cohomology groups are infinite dimensional.
%
In the logarithmic setting,  arguing as in the proof of the Theorem and using the logarithmic Kodaira--Akizuki--Nakano vanishing theorem due to Zou \cite{Zou26}, 
we immediately obtain the following logarithmic version of Ramanujam's counterexample, which generalizes \cite[Counterexample~4.12]{Wat26a}.

\begin{corollary}
  Let $X$, $L$, $N$, $Z$, and $\pi:\tl{X}\longrightarrow X$ be as in the Theorem.
  Let $D$ be a simple normal crossing divisor on $X$ with finitely many irreducible components such that $D\cap Z=\emptyset$, and set $\tl{D}:=\pi^{-1}(D)$ and $\tl{L}:=\pi^*L$.
  Then there exists a singular Hermitian metric $\tl{h}$ on $\tl{L}$, constructed in the same way as in the Theorem, such that, for every integer $p$ with $n/2<p\leq n-1$, we have
  \[
    \dim_{\mathbb{C}}H^p\bigl(\tl{X},\Omega_{\tl{X}}^p(\log\tl{D})\otimes\tl{L}\otimes\mathscr{I}(\tl{h})\bigr)=N.
  \]
\end{corollary}

\section{Proof of the Theorem}

\begin{proof}
  Let $h$ be a smooth Hermitian metric on $L$ with positive curvature, i.e., $\omega:=i\Theta_{L,h}>0$ on $X$.
Here, $\tl{X}$ is clearly weakly pseudoconvex since $\pi$ is proper.

\begin{step}[Construction of a strictly positive singular Hermitian metric]

For each $j\in\cal{N}$, take a relatively compact coordinate neighborhood $U_j$ of $x_j$ such that the family $\{U_j\}_{j\in\cal{N}}$ is pairwise disjoint and locally finite, and $L|_{U_j}$ is holomorphically trivial.
Set $E_j:=\pi^{-1}(x_j)\simeq\mathbb{P}^{n-1}$. Following the construction in \cite[Lemma 3.2]{Wat25}, we construct a smooth Hermitian metric on $\mathcal{O}_{\tl{X}}(E_j)$ using the negative normal bundle of $E_j$.
Let $\rho_j:\pi^{-1}(U_j)\longrightarrow\mathbb{P}^{n-1}$ be the natural projection induced by the local model of the blow-up. Under the natural isomorphism
\[
  \mathcal{O}_{\tl{X}}(E_j)|_{\pi^{-1}(U_j)}\simeq\rho_j^*\mathcal{O}_{\mathbb{P}^{n-1}}(-1),
\]
we equip $\mathcal{O}_{\tl{X}}(E_j)|_{\pi^{-1}(U_j)}$ with the smooth Hermitian metric $h_j^0:=\rho_j^*h_{\mathrm{FS}}^*$, where $h_{\mathrm{FS}}$ is the Fubini--Study metric on $\mathcal{O}_{\mathbb{P}^{n-1}}(1)$.
Let $\sigma_j$ be the canonical section of $\mathcal{O}_{\tl{X}}(E_j)$ defining $E_j$.
Choose a cutoff function $\chi_j\in C_c^\infty(U_j)$ with $0\leq\chi_j\leq1$ which is identically $1$ near $x_j$, and set $\tl{\chi}_j:=\pi^*\chi_j$.
We define a smooth Hermitian metric $h_j$ on $\mathcal{O}_{\tl{X}}(E_j)$ by
\[
  h_j:=h_j^0|\sigma_j|_{h_j^0}^{-2(1-\tl{\chi}_j)}
\]
on $\pi^{-1}(U_j)\setminus E_j$. Since $h_j=h_j^0$ near $E_j$, the metric extends smoothly across $E_j$.
Moreover, since $|\sigma_j|_{h_j}^2=1$ outside $\pi^{-1}(\operatorname{Supp}\chi_j)$, it extends to a smooth Hermitian metric on $\mathcal{O}_{\tl{X}}(E_j)$ over $\tl{X}$ via the natural trivialization induced by $\sigma_j$. Set
\[
  \eta_j:=\frac{i}{2\pi}\Theta_{\mathcal{O}_{\tl{X}}(-E_j),h_j^*}.
\]

By construction, $\eta_j$ is a smooth closed real $(1,1)$-form with compact support in $\pi^{-1}(U_j)$.
Furthermore, we have $\eta_j=\rho_j^*\omega_{\mathrm{FS}}$ on a neighborhood of $E_j$, and in particular $\eta_j|_{E_j}=\omega_{\mathrm{FS}}$, where $\omega_{\mathrm{FS}}$ denotes the normalized Fubini--Study form on $\mathbb{P}^{n-1}$.
%
Since $\eta_j$ compensates for the degeneracy of $\pi^*\omega$ along $E_j$, and the possible negative contribution of $\eta_j$ is supported on a compact subset of $\pi^{-1}(U_j)\setminus E_j$,
we may choose sufficiently small constants $0<\delta_j<1$ for all $j\in\cal{N}$ such that
\[
  \tl{\omega}:=\pi^*\omega+2\pi\sum_{j\in\cal{N}}\delta_j\eta_j
\]
is a K\"ahler form on $\tl{X}$. 

We equip $\tl{L}=\pi^*L$ with the singular Hermitian metric
\[
  \tl{h}:=\pi^*h\prod_{j\in\cal{N}}|\sigma_j|_{h_j}^{-2\delta_j}.
\]
By the local finiteness of $\{U_j\}_{j\in\cal{N}}$ and the construction of the metrics $h_j$, the above sum and product are well-defined.
By the Poincar\'e--Lelong formula \cite{Dem-book}, we obtain
\[
  i\Theta_{\tl{L},\tl{h}}=\tl{\omega}+2\pi\sum_{j\in\cal{N}}\delta_j[E_j]\geq\tl{\omega}
\]
in the sense of currents.
Furthermore, $\tl{h}$ has analytic singularities modulo smooth functions along $E$.
Since $0<\delta_j<1$ for all $j\in\cal{N}$ and the exceptional divisors are pairwise disjoint, we have $\mathscr{I}(\tl{h})=\mathcal{O}_{\tl{X}}$.
\end{step}

\begin{step}[Construction of linearly independent cohomology classes]
  Fix an integer $1\leq p\leq n-1$. For each $j\in\cal{N}$, let $s_j$ be a local holomorphic frame of $L|_{U_j}$ and set
  \[
    \alpha_j:=\eta_j^p\otimes\pi^*s_j
  \]
  on $\pi^{-1}(U_j)$. Since $\eta_j$ is closed and has compact support in $\pi^{-1}(U_j)$, extending $\alpha_j$ by zero yields a $\dbar$-closed smooth form $\alpha_j\in A^{p,p}(\tl{X},\tl{L})$.
  By the Dolbeault isomorphism, $\alpha_j$ defines a cohomology class $[\alpha_j]\in H^p(\tl{X},\Omega_{\tl{X}}^p\otimes\tl{L})$.

  We claim that the family $\{[\alpha_j]\}_{j\in\cal{N}}$ is linearly independent.
  Let $\cal{N}_0\subset \cal{N}$ be an arbitrary finite subset and suppose that $\sum_{j\in\cal{N}_0}c_j[\alpha_j]=0$ for some $c_j\in\mathbb{C}$.
  Then there exists $\beta\in A^{p,p-1}(\tl{X},\tl{L})$ such that $\sum_{j\in\cal{N}_0}c_j\alpha_j=\dbar\beta$.
  For each $k\in\cal{N}_0$, let $\iota_k:E_k\hookrightarrow\tl{X}$ denote the inclusion.
  By the construction of $\eta_j$ in Step~1 and the pairwise disjointness of the $U_j$, we have
  \[
    \iota_k^*\alpha_j=
    \begin{cases}
      \omega_{\mathrm{FS}}^p\otimes s_k(x_k)
      & \text{if }j=k,\\
      0 & \text{if }j\neq k,
    \end{cases}
  \]
  under the natural identifications $E_k\simeq\mathbb{P}^{n-1}$ and $\tl{L}|_{E_k}\simeq\mathcal{O}_{E_k}\otimes_{\mathbb{C}}L_{x_k}$. Hence
  \[
    c_k\omega_{\mathrm{FS}}^p\otimes s_k(x_k)=\dbar(\iota_k^*\beta).
  \]
  Take a $p$-dimensional linear projective subspace $P_k\simeq\mathbb{P}^p$ of $E_k$.
  Restricting this identity to $P_k$ and applying Stokes' theorem, we obtain
  \[
    c_k s_k(x_k)\int_{P_k}\omega_{\mathrm{FS}}^p=0.
  \]
  Here we have used the fact that the restriction of $\beta$ to $P_k$ is of type $(p,p-1)$, and hence its $\partial$-derivative vanishes identically, i.e., $d(\beta|_{P_k})=\dbar(\beta|_{P_k})$.
  Since $s_k(x_k)\neq 0$ and $\int_{P_k}\omega_{\mathrm{FS}}^p>0$, we obtain $c_k=0$.

  As $k\in\cal{N}_0$ and the finite subset $\cal{N}_0\subset \cal{N}$ are arbitrary, the family $\{[\alpha_j]\}_{j\in\cal{N}}$ is linearly independent.
  Together with $\mathscr{I}(\tl{h})=\mathcal{O}_{\tl{X}}$, for every $1\leq p\leq n-1$, this implies that
  \[
    \dim_{\mathbb{C}}H^p\bigl(\tl{X},\Omega_{\tl{X}}^p\otimes\tl{L}\otimes\mathscr{I}(\tl{h})\bigr)\geq N.
  \]
  In particular, if $N=+\infty$, these cohomology groups are infinite dimensional.
\end{step}

\begin{step}[Determination of the dimension]
  It remains to prove equality when $N<+\infty$ and $2p>n$.
  The blow-up formula for bundle-valued Dolbeault cohomology on compact complex manifolds was established in \cite[Theorem~1.2]{RYY20}.
  In particular, Ramanujam's example can be described by means of this formula; see \cite[Example~6.5]{RYY20}.
  Since $X$ is not necessarily compact, we instead apply the blow-up formula in \cite[Theorem~1.2]{Men20} locally on $X$.

  For each $j\in\cal{N}$, take a sufficiently small Stein coordinate neighborhood $V_j\Subset U_j$ centered at $x_j$.
  Since $\pi^{-1}(V_j)$ is the blow-up of $V_j$ at $x_j$, the blow-up formula \cite[Theorem~1.2]{Men20} and Cartan's Theorem B yield, for every $b>0$,
  \[
    \begin{aligned}
      H^b(\pi^{-1}(V_j),\Omega_{\tl{X}}^p)&\simeq H^b(V_j,\Omega_X^p)\oplus\bigoplus_{\ell=1}^{n-1}H^{b-\ell}\big(\{x_j\},\Omega_{\{x_j\}}^{p-\ell}\big)\\
      &\simeq
      \begin{cases}
        \mathbb{C} & \text{if }b=p,\\
        0 & \text{if }b\neq p.
      \end{cases}
    \end{aligned}
  \]
  Since $\pi$ is biholomorphic outside $Z$, Hartogs' extension theorem yields $\pi_*\Omega_{\tl{X}}^p\simeq\Omega_X^p$.
  For $b>0$, the higher direct image sheaf $R^b\pi_*\Omega_{\tl{X}}^p$ is supported on $Z$.
  Taking the direct limit over shrinking Stein coordinate neighborhoods of each $x_j$, we obtain $R^b\pi_*\Omega_{\tl{X}}^p=0$ for $p\ne b>0$, and $\dim_{\mathbb{C}}(R^p\pi_*\Omega_{\tl{X}}^p)_{x_j}\leq 1$.
  By the projection formula, we have $R^b\pi_*(\Omega_{\tl{X}}^p\otimes\tl{L})\simeq(R^b\pi_*\Omega_{\tl{X}}^p)\otimes L$.
  Since $Z$ consists of $N$ distinct points, we obtain
  \[
    \dim_{\mathbb{C}}H^0\bigl(X,R^p\pi_*(\Omega_{\tl{X}}^p\otimes\tl{L})\bigr)\leq N.
  \]

  Consider the Leray spectral sequence
  \[
    E_2^{a,b}=H^a\bigl(X,R^b\pi_*(\Omega_{\tl{X}}^p\otimes\tl{L})\bigr)\Longrightarrow H^{a+b}(\tl{X},\Omega_{\tl{X}}^p\otimes\tl{L}).
  \]
  Since $2p>n$, the Kodaira--Akizuki--Nakano vanishing theorem for weakly pseudoconvex manifolds \cite[Chapter~VIII, Theorem~5.6]{Dem-book} yields $E_2^{p,0}\simeq H^p(X,\Omega_X^p\otimes L)=0$.
  Furthermore, $E_2^{p-b,b}=0$ for $0<b<p$ by the vanishing of the corresponding higher direct image sheaves.
  Hence the only possibly nonzero term of total degree $p$ on the $E_2$-page is $E_2^{0,p}$.
  The filtration induced by the Leray spectral sequence (see \cite[Chapter IV]{Dem-book}) therefore yields
  \[
    \begin{aligned}
      \dim_{\mathbb{C}}H^p(\tl{X},\Omega_{\tl{X}}^p\otimes\tl{L})=\dim_{\mathbb{C}}E_\infty^{0,p} \leq \dim_{\mathbb{C}}E_2^{0,p}\leq N.
    \end{aligned}
  \]
  Combining this upper bound with the lower bound established in Step~2 and using $\mathscr{I}(\tl{h})=\mathcal{O}_{\tl{X}}$, we conclude that
  \[
    \dim_{\mathbb{C}}H^p\bigl(\tl{X},\Omega_{\tl{X}}^p\otimes\tl{L}\otimes\mathscr{I}(\tl{h})\bigr)=N.
  \]
\end{step}

\noindent
This completes the proof.
\end{proof}


\medskip
\noindent
{\bf Acknowledgement.} 
The author is supported by Grant-in-Aid for Early-Career Scientists $\sharp$26K16989 from the Japan Society for the Promotion of Science (JSPS).

\medskip
\noindent
{\bf AI disclosure.}
ChatGPT was used as a supplementary aid for English-language
editing, literature searches, and mathematical discussions.
The mathematical ideas and overall proof strategy of the main
result are the author's own, except for ChatGPT's suggestion
to use Stokes' theorem.
The author independently verified all arguments and references
and takes full responsibility for this paper.

\end{document}